\documentclass[11pt, a4paper]{amsart}

\usepackage{a4, a4wide}
\usepackage{amssymb}
\usepackage{amsmath}
\usepackage{amsthm}
\usepackage{amstext}
\usepackage{amscd}
\usepackage{latexsym}
\usepackage{graphics}
\usepackage{color}
\usepackage{enumitem}
\usepackage{tikz-cd}
\usepackage{stmaryrd}
\usepackage{bm}
\usepackage{longtable}
\usepackage[T1, T5]{fontenc}
\usepackage[all]{xy}
\usepackage[textsize=scriptsize]{todonotes}

\usepackage[colorlinks, pagebackref]{hyperref}
\hypersetup{
  colorlinks=true,
  citecolor=blue,
  linkcolor=blue,
  urlcolor=blue}

\makeatletter
\def\@tocline#1#2#3#4#5#6#7{\relax
  \ifnum #1>\c@tocdepth 
  \else
    \par \addpenalty\@secpenalty\addvspace{#2}%
    \begingroup \hyphenpenalty\@M
    \@ifempty{#4}{%
      \@tempdima\csname r@tocindent\number#1\endcsname\relax
    }{%
      \@tempdima#4\relax
    }%
    \parindent\z@ \leftskip#3\relax \advance\leftskip\@tempdima\relax
    \rightskip\@pnumwidth plus4em \parfillskip-\@pnumwidth
    #5\leavevmode\hskip-\@tempdima
      \ifcase #1
      \or\or \hskip 2em \or \hskip 2em \else \hskip 3em \fi%
      #6\nobreak\relax
    \dotfill\hbox to\@pnumwidth{\@tocpagenum{#7}}\par
    \nobreak
    \endgroup
  \fi}
\makeatother

\theoremstyle{plain}

\newtheorem{introtheorem}{Theorem}[]
\newtheorem{theorem}{Theorem}[section]

\newtheorem{lemma}[theorem]{Lemma}
\newtheorem{corollary}[theorem]{Corollary}
\newtheorem{proposition}[theorem]{Proposition}

\theoremstyle{definition}

\newtheorem{remark}[theorem]{Remark}

\newtheorem{definition}[theorem]{Definition}

\numberwithin{equation}{section}

\def\<{\langle}
\def\>{\rangle} 
\def\-{\overline} 
\def\~{\widetilde}

\def\@{\mathcal}
\def\!{\mathscr}
\def\#{\mathbb}
\def\_{\underline}

\newcommand{\Frac}{{\rm Frac}}

\newcommand{\Hom}{{\rm Hom}}

\newcommand{\im}{{\rm Im}}
\newcommand{\Spec}{{\rm Spec \,}}

\newcommand{\Id}{{\rm Id}}
\newcommand{\Gal}{{\rm Gal}}

\newcommand{\pr}{{\rm pr}}
\newcommand{\Supp}{{\rm Supp}}
\newcommand{\Par}{{\rm Par}}

\input{xy}
\xyoption{all}

\begin{document}

\title[Retract rationality, $R$-equivalence and weak approximation]{Retract rationality, $R$-equivalence and weak approximation in semisimple simply connected groups}

\author{Anand Sawant}
\address{School of Mathematics, Tata Institute of Fundamental Research, Homi Bhabha Road, Colaba, Mumbai 400005, India.}
\email{asawant@math.tifr.res.in}
\date{}

\begin{abstract}
We show the equivalence of retract rationality and universal $R$-triviality for all semisimple, simply connected groups over a field by proving a lifting theorem for $R$-trivial elements in the group. As a consequence, we obtain weak approximation for the subgroup of $R$-trivial elements in all semisimple, simply connected, absolutely almost simple groups. The main novelty of our methods is the use of certain geometric constructions arising from the relationship between $R$-equivalence classes and $\#A^1$-connected components of anisotropic groups, which allow us to give uniform proofs in both isotropic and anisotropic cases.
\end{abstract}

\maketitle
\tableofcontents

\section{Introduction}
\label{section introduction}

The notion of $R$-equivalence of points on an algebraic variety was introduced by Manin \cite{Manin} as a measure of its deviation from rationality and was studied in the context of algebraic groups for the first time by Colliot-Th\'el\`ene and Sansuc \cite{CTS77}. In view of Grothendieck's theorem that every reductive group over an arbitrary field is unirational \cite{SGA3-2}, several weaker notions of rationality have been introduced and studied. Saltman \cite{Saltman} introduced the notion of retract $k$-rationality of a variety, which means that some nonempty open subscheme of the variety is a retract of an open subscheme of affine space over $k$. This is an example of a near-rationality property that is easier to verify than $k$-rationality or stable $k$-rationality, while still being strong enough to imply triviality of unramified cohomological invariants. In this article, we restrict ourselves to (connected) reductive algebraic groups over a field. In this context, these near-rationality properties are related as follows (see \cite{CTS-Mumbai}).
\[
\begin{split}
\text{$k$-rational}~ \Rightarrow ~ \text{stably $k$-rational} ~ \Rightarrow  & ~ \text{retract $k$-rational} ~ \Rightarrow ~ \text{$k$-unirational}  \\
& \quad \quad \quad \quad \Downarrow\\
& \text{universally $R$-trivial}
\end{split}
\]
It is a classical open question \cite[Questions 7.5(2)]{Gille} whether the properties of universal $R$-triviality and retract $k$-rationality are equivalent for reductive groups over a field; see Definition \ref{defn:R} and Definition \ref{def:retract rational} for precise definitions. The answer is known to be affirmative for tori by the work of Colliot-Thélène and Sansuc \cite{CTS77}, and for isotropic, semisimple, simply
connected, absolutely almost simple groups by \cite[Théorèmes 5.9
and 7.2]{Gille}. One of the aims of this article is to answer this question in the affirmative for all semisimple, simply
connected groups over a field. If $k$ is a finite field, Lang’s theorem \cite{Lang} implies that every connected reductive group over $k$ is quasi-split. In particular, every nontrivial semisimple $k$-group has a proper $k$-parabolic subgroup and is isotropic. Thus, in order to handle anisotropic, semisimple, simply connected groups, it suffices to assume that the base field $k$ is infinite.

\begin{introtheorem}[Theorem \ref{thm:retract}]
\label{intro-thm:retract}
Let $k$ be an infinite field and let $G$ be a semisimple, simply connected $k$-group. The following conditions are equivalent:
\begin{enumerate}[label=$(\arabic*)$]
\item $G$ is universally $R$-trivial;
\item $G$ is retract $k$-rational.
\end{enumerate}
\end{introtheorem}

In order to prove the nontrivial implication $(1) \Rightarrow (2)$, we invoke Saltman's criterion for retract $k$-rationality \cite[Theorem 3.8]{Saltman}, which says that a variety $X$ over $k$ is retract $k$-rational if and only if $X$ has a nonempty open subscheme $U$ such that for any local $k$-algebra $(A, \mathfrak m)$ with residue field $F$, the canonical map $U(A) \to U(F)$ is surjective. See \cite[Lemme 5.2]{Gille} for the version of the criterion in the context of algebraic groups. In the case of a universally $R$-trivial group $G$, we have $G(F) = RG(F)$ for any field $F/k$. Thus, the key ingredient in the proof of Theorem \ref{intro-thm:retract} is a lifting statement for elements in a semisimple, simply connected group that are $R$-equivalent to identity.

\begin{introtheorem}[Theorem \ref{thm:lifting}]
\label{intro-thm:lifting}
Let $k$ be an infinite field and let $G$ be a semisimple, simply connected, absolutely almost simple group over $k$. For every local $k$-algebra $(A,\mathfrak m)$ with residue field $F$, one has
\[
RG(F)\subseteq\im\left(G(A)\to G(F)\right),
\]
where $RG(F)$ denotes the subgroup of elements of $G(F)$ that are $R$-equivalent to identity.
\end{introtheorem}

As an application of Theorem \ref{intro-thm:lifting}, we show weak approximation for $R$-trivial elements in semisimple, simply connected anisotropic groups. The study of weak approximation in the setting of algebraic groups is classical; for example, it is well known that all semisimple simply connected and semisimple adjoint groups over global fields have weak approximation (see \cite{Kneser1}, \cite{Kneser2}, \cite{Harder}, \cite{Platonov1}, \cite{Platonov2}). In view of Platonov's counterexample \cite{Platonov-counterexample} to the Kneser-Tits conjecture (see \cite{Gille} for an extensive survey), it is natural to ask if weak approximation holds for $R$-trivial elements. Over a number field, $RG(k)$ is dense in $\prod_{v\in S}RG(k_v)$ for every connected linear algebraic $k$-group $G$ and every finite set $S$ of places of $k$ \cite[Theorem 4.22]{Thang}. When $G$ is semisimple, simply connected, absolutely almost simple, and isotropic, weak approximation holds for $R$-trivial elements \cite[Proof of Lemme 5.6 and Th\'eor\`eme 7.2]{Gille}. We obtain the following uniform statement covering both isotropic and anisotropic groups.

\begin{introtheorem}[Theorem \ref{thm:weak-approximation-R}]
\label{intro-thm:weak}  
Let $k$ be an infinite field and let $G$ be a semisimple, simply connected, absolutely almost simple group over $k$. Let $K/k$ be a field extension and let $S$ be a finite set of pairwise independent nontrivial valuations of $K$. For $v\in S$, let $K_v$ denote the completion of $K$ at $v$. Then the natural diagonal map
\[
RG(K) \to \prod_{v\in S}RG(K_v)
\]
has dense image (with respect to the product of the induced valuation topologies).
\end{introtheorem}

The reason for the lifting property (Theorem \ref{intro-thm:lifting}) to hold in the case  when $G$ is isotropic over $k$ is quite simple. Choose a pair $P,P^-$ of opposite minimal proper $k$-parabolic subgroups of $G$. For every field extension $F/k$, one has
\[
RG(F) = \langle R_u(P)(F), R_u(P^-)(F)\rangle =: G(F)^+ 
\]
by \cite[Fait 4.3(2), Th\'eor\`eme 7.2]{Gille}. Since the underlying $k$-varieties of $R_u(P)$ and $R_u(P^-)$ are affine spaces, the Saltman criterion holds for them to yield both Theorem \ref{intro-thm:lifting} and Theorem \ref{intro-thm:retract} in the isotropic case. In other words, the natural quotient maps 
\[
G(F)/G(F)^+ \to G(F)/\text{naive $\#A^1$-homotopies} \to G(F)/R
\]
are isomorphisms for every field extension $F/k$, when $G$ is isotropic, semisimple, simply connected and absolutely almost simple over $k$.

However, in the case where $G$ is anisotropic over $k$, there are no nonconstant morphisms from the affine line to $G$. As a result, $G(k)^+$ is the trivial group and one cannot directly use an argument as above. We now outline the methods used in our proofs, which are inspired by the relationship between $R$-equivalence classes and $\#A^1$-homotopies in anisotropic groups, first investigated in \cite{Balwe-Sawant-IMRN1}. For a semisimple simply connected group $G$ and any field extension $F/k$, one can uniformly address the isotropic and anisotropic cases by an isomorphism \cite{BHS}
\[
\pi_0^{\#A^1}(G)(F) = G(F)/\text{genuine $\#A^1$-homotopies} \xrightarrow{\simeq} G(F)/R,
\]
where $\pi_0^{\#A^1}(G)$ denotes the Nisnevich sheaf of $\#A^1$-connected components of $G$. In the case when $G$ is anisotropic, the description of these genuine $\#A^1$-homotopies in terms of elementary $\#A^1$-ghost homotopies (Definition \ref{defn:ghost}) is of particular use. In naive terms, these are morphisms from an elementary Nisnevich cover of $\#A^1$ to $G$, which are naively $\#A^1$-homotopic on the overlap. 

Given that the proof of the equivalence of retract $k$-rationality and universal $R$-triviality in the isotropic case involves lifting naive $\#A^1$-homotopies connecting a point of $G$ to identity over the residue field $F$ of a local $k$-algebra $A$ to $A$, we can ask if it is possible to lift $\#A^1$-ghost homotopies connecting a point of $G$ to identity in the anisotropic case analogously. It turns out to be problematic to lift whole $\#A^1$-ghost homotopies from $F$ to $A$. However, the naive $\#A^1$-homotopy data on the overlap does lift from $F$ to $A$. This data can be used to obtain a $G$-torsor on $\#P^1_A$.
The idea is to lift factors belonging to the unipotent radicals of opposite parabolic subgroups occurring in the naive $\#A^1$-homotopy part of the $\#A^1$-ghost homotopy description and use their product as transition functions for a $G$-torsor on $\#P^1_A$, whose closed fiber is trivialized by the original $\#A^1$-ghost homotopy. A trivialization of this torsor on $\#P^1_A$ gives, by evaluation at $0$ and $1$, the required lift of the endpoints of the elementary $\#A^1$-ghost homotopy that we began with without lifting the entire $\#A^1$-ghost homotopy. This idea of constructing a $G$-torsor on $\#P^1_A$ and using its triviality is clearly inspired by the recent works on the Grothendieck-Serre conjecture (see \cite{CesnaviciusQS}, \cite{CF}, \cite{BCS}). 

In Section \ref{section preliminaries}, we recall basic definitions regarding $R$-equivalence, $\#A^1$-ghost homotopies and retract rationality. The main technical ingredient in the proof is lifting prescribed pairs of opposite parabolics on finitely many points on the closed fiber of the affine line over a local $k$-algebra to an appropriate \'etale neighbourhood of a finite flat divisor. This is achieved in Section \ref{section lifting parabolics}. We then prove Theorem \ref{intro-thm:lifting} and Theorem \ref{intro-thm:retract} in Section \ref{section main theorem}. The application to weak approximation is obtained in Section \ref{section weak approx}.

\subsubsection*{\bf Conventions and notation} We always denote the base field by $k$. Section \ref{section lifting parabolics} onwards, we assume that $k$ is infinite. When $(A,\mathfrak m)$ is a local $k$-algebra, $\mathfrak m$ denotes the maximal ideal of $A$ and $F=A/\mathfrak m$ denotes its residue field. For a commutative ring $A$, an $A$-scheme $X$ and an $A$-algebra $B$, we write $X_B = X \times_{\Spec A} \Spec B$ and $X(B) = \Hom_A(\Spec B,X)$. For an $A$-morphism $p: X\to Y$, we write $p_B: X_B\to Y_B$ for its base change. In particular, when $(A, \mathfrak m)$ is local with residue field $F$, we denote by $p_F$ the induced morphism on closed fibers. For a closed point $s \in \#A^1_K$, for a field extension $K/k$, we write $K(s)$ for the residue field of $s$. A finite set of closed points is always given the reduced induced subscheme structure.

\subsubsection*{\bf Acknowledgements} I thank R. Parimala for bringing the question of weak approximation for $R$-trivial elements in anisotropic groups to my attention and for encouragement. The key driving ingredient of the proof of the main theorem was conceived during ``Thematic Programme on Rational Points, Algebraic Cycles and the Local-Global Principle'' at Lodha Mathematical Sciences Institute (LMSI) in Mumbai. I thank the authors of \cite{BCS} for their lectures at LMSI and the LMSI for hospitality. I also thank Chetan Balwe and Amit Hogadi for discussions and collaboration over the years, while developing an approach to prove the equivalence of retract rationality and universal $R$-triviality using $\#A^1$-ghost homotopies. This material is based upon work supported by the National Science Foundation under Grant No. DMS-2424139 while I was in residence at the Simons Laufer Mathematical Sciences Institute (SLMath) in Berkeley, California, during the Fall 2026 semester; I thank SLMath for the excellent working conditions. I acknowledge the support of SERB MATRICS grant MTR/2023/000228 and the Department of Atomic Energy, Government of India, under project no. 12-R\&D-TFR-5.01-0500.

\subsubsection*{\bf Declaration} All the main ideas and arguments in this paper were human-conceived, and the paper was written without any use of AI/LLM tools. An AI/LLM tool was used to proofread and check for correctness by asking it to provide a referee-style report, some points from which were incorporated. The output of the tool resulted only in minor modifications without any changes to any of the statements of mathematical results in this paper.

\section{Preliminaries on \texorpdfstring{$R$}{R}-equivalence, \texorpdfstring{$\#A^1$}{A1}-ghost homotopies and retract rationality}
\label{section preliminaries}

In this section, we collect the basic definitions and properties around $R$-equivalence classes in algebraic groups that are relevant for the rest of the article and mention the relationship between $R$-equivalence classes and $\#A^1$-connected components. The notion of $\#A^1$-connected components can be treated as a blackbox here since it does not play any direct role in the proofs of our main results. However, this relationship leads to the key geometric notion of an $\#A^1$-ghost homotopy (see Definition \ref{defn:ghost}), which plays a crucial role in our proofs.

\begin{definition}
\label{defn:R}    
Let $G$ be an algebraic group over a field $k$ and let $K/k$ be a field extension. We say that $x, y \in G(K)$ are \emph{$R$-equivalent} and write $x \sim_R y$ if there exists a rational map $h: \#A^1_K \dashrightarrow G_K$ defined at $0$ and $1$ with $h(0)=x$ and $h(1)=y$. It is easy to verify that $\sim_R$ is an equivalence relation on $G(K)$. If $e$ denotes the identity element of $G$, then  
\[
RG(K):=\{g \in G(K)| g \sim_R e\}
\]
is a normal subgroup of $G(K)$, called the subgroup of \emph{$R$-trivial} elements. We write $G(K)/R: = G(K)/RG(K)$. We say that $G$ is \emph{universally $R$-trivial} if $G(K)/R$ is trivial for every field extension $K/k$.
\end{definition}

We refer the reader to \cite{Milne-algebraic groups} and \cite[Appendix A]{Conrad-Gabber-Prasad} for basic facts from algebraic group theory. A semisimple, simply connected algebraic group $G$ over a field $k$ is called \emph{isotropic} if every almost simple factor of $G$ contains a non-central $k$-subgroup-scheme isomorphic to $\#G_m$.  A semisimple, simply connected algebraic group is \emph{anisotropic} if it contains no subgroup isomorphic to $\#G_m$.

Let $G$ be a semisimple, simply connected and absolutely almost simple algebraic group over an arbitrary field $k$.  The \emph{Whitehead group} of $G$ over the field extension $K$ of $k$ is defined to be 
\[
W(K, G):=G(K)/G(K)^+, 
\]
where $G(K)^+$ is the subgroup generated by the unipotent radicals $R_u(P)(K)$ as $P$ ranges over the $K$-parabolic subgroups of $G_K$.  See \cite{Gille} for a detailed discussion of Whitehead groups and $R$-equivalence classes.  As a consequence of affine homotopy invariance of Nisnevich locally trivial $G$-torsors for isotropic groups $G$ (see \cite[Theorem 3.3.7]{AHW2} for the statement over infinite fields and \cite[Theorem 2.4]{AHW3} for the statement over finite fields), if $G_K$ is in addition isotropic, the natural map $W(K, G) \to G(K)/R$ factors through $\pi_0^{\#A^1}(G)(K)$ and induces bijections
\begin{equation}
\label{eqn:isotropicR-eqivalence}
W(K, G) \xrightarrow{\simeq} \pi_0^{\#A^1}(G)(K) \xrightarrow{\simeq} G(K)/R,  
\end{equation}
by \cite[Th\'eor\`eme 7.2]{Gille}. In the case $G_K$ is anisotropic, the group $G(K)^+$ is trivial.  However, it was shown in \cite{Balwe-Sawant-IMRN1} and \cite[Theorem 3.2]{BHS} that over any field $K$, there is a bijection 
\[
\pi_0^{\#A^1}(G)(K) \xrightarrow{\simeq} G(K)/R. 
\]
By the main theorem of \cite{Balwe-Sawant-IMRN1} and \cite[Proof of Theorem 3.2]{BHS}, the group $\pi_0^{\#A^1}(G)(K)$ is the quotient of $G(K)$ by the equivalence relation generated by \emph{elementary $\#A^1$-ghost homotopies}, defined below.  These are simplified versions of general $\#A^1$-ghost homotopies, the formalism of which can be found in \cite[Section 2.2]{Balwe-Sawant-G&T}.

\begin{definition}
\label{defn:ghost}    
Let $G$ be an algebraic group over $k$, let $U$ be a smooth $k$-scheme, and let $x_0, x_1 \in G(U)$. An \emph{elementary $\#A^1$-ghost homotopy} from $x_0$ to $x_1$ consists of the following data:
\begin{enumerate}
\item An elementary Nisnevich cover
\[
\{p_V: V \hookrightarrow \#A^1_U,
  p_W: W \to \#A^1_U\},
\]
where $p_V$ is an open immersion and $p_W$ is an \'etale morphism inducing an isomorphism over the reduced complement of $V$.

\item Sections $h_V \in G(V)$ and $h_W \in G(W)$ and, for $i=0,1$, a morphism $\sigma_i \colon U \to V \amalg W$ such that $(p_V \amalg p_W)\circ \sigma_i = i_U$ and $(h_V \amalg h_W)\circ \sigma_i = x_i$, where $i_U: U \to \#A^1_U$ denotes the $i$-section.

\item An $\#A^1$-chain homotopy on $V\times_{\#A^1_U}W$ joining $\pr_V^*h_V$ to $\pr_W^*h_W$, that is, there exist $H_1,\ldots, H_n: (V\times_{\#A^1_U}W) \times \#A^1 \to G$ satisfying
$ H_1(0)=\pr_V^*h_V$, $H_j(1)=H_{j+1}(0)$, for $1 \leq j <n$, and $H_n(1)=\pr_W^*h_W$. \end{enumerate}
\end{definition}

By \cite[Lemma 2.4 and Remark 2.5]{Balwe-Sawant-IMRN1}, two points of $G(U)$ connected by an elementary $\#A^1$-ghost homotopy have the same image in $\pi_0^{\#A^1}(G)(U)$.

\begin{definition}
\label{def:retract rational}
An integral $k$-scheme $X$ is \emph{retract $k$-rational} if there exist nonempty open subschemes $U \subset X$ and $V \subset \#A^n_k$, for some $n \geq 0$, and $k$-morphisms
\[
U \xrightarrow{s} V \xrightarrow{r} U
\]
such that $r \circ s = \Id_U$.
\end{definition}

\begin{remark}
In case of a semisimple, simply connected algebraic group $G$ over $k$, retract $k$-rationality implies universal $R$-triviality. The standard argument in the case when $k$ is infinite is recalled in the proof of Theorem \ref{thm:retract}. Moreover, universal $R$-triviality is equivalent to $\#A^1$-connectedness (that is, triviality of the sheaf $\pi_0^{\#A^1}(G)$).  In general, the equivalence of universal $R$-triviality and $\#A^1$-connectedness holds for smooth proper schemes \cite{BHS-JAG}. It is an open question in general whether retract $k$-rationality is equivalent to $\#A^1$-connectedness \cite[Remark 2.3.11]{Asok-Morel} for smooth proper schemes over a field.
\end{remark}

\section{Lifting parabolics}
\label{section lifting parabolics}

The aim of this section is to prove a key technical ingredient in the proof of the main lifting theorem for $R$-trivial elements. We will henceforth work over an infinite field $k$. Let $G$ be a semisimple, simply connected, absolutely almost simple group over $k$. Our main aim is to handle anisotropic groups $G$. Any $R$-equivalence $x \sim_R y$ in $G(F)$ for a field extension $F/k$ gives rise to the data $\{ U \hookrightarrow \#A^1_F, S = \#A^1_F - U\}$, where $U$ is the largest open subset on which the $R$-equivalence is defined and $S$ is a finite set of points such that for every $s \in S$, the base change of $G$ to the residue field of $s$ is isotropic. This is the key observation used in \cite{Balwe-Sawant-IMRN1} and \cite{BHS} extending every $R$-equivalence to an $\#A^1$-ghost homotopy in the sense of Definition \ref{defn:ghost}. In view of Saltman's criterion \cite[Theorem 3.8]{Saltman}, given a local $k$-algebra $(A, \mathfrak m)$ with residue field $F$, we wish to study to what extent $\#A^1$-ghost homotopies defined over the closed fiber $\Spec F$ lift to all of $\Spec A$. Thus, we need a corresponding lifting statement for pairs of prescribed opposite parabolics in $G$ base changed to the residue fields $F(s)$ of the points $s$ in $S$. Given a noetherian local $k$-algebra $A$ with residue field $F$ and $S$ nonempty, Proposition \ref{prop:support} lifts these prescribed pairs to an \'etale neighborhood of a finite flat divisor in $\#A^1_A$ whose closed fiber contains $S$.

The construction follows the Bertini argument of Ojanguren–Panin \cite[Lemma 7.2]{OP}, in the form developed by \v{C}esnavi\v{c}ius \cite[Lemma 6.2.2]{CesSurvey}; compare also its application to parabolic schemes in \cite[Proof of Theorem 3.5]{CF}.  The following lemma adapts the proof of \cite[Lemma 6.2.2]{CesSurvey}. 

\begin{lemma}
\label{lem:relative-multisection}
Let $(A,\mathfrak m)$ be a noetherian local ring with infinite residue field $F$, let $I\subseteq\mathfrak m$ be an ideal, and put $R=A/I$. Let $X$ be a smooth projective $A$-scheme of pure relative dimension $d\geq 1$, and let $U\subset X$ be an open subscheme such that $U_F$
is dense in $X_F$. For every nonzero finite flat $R$-algebra $B$ with $B\otimes_R F$ reduced and every $x\in U(B)$, there exist a finite faithfully flat $A$-algebra $\~A$, an $A$-algebra homomorphism $a:\~A\to B$, and a point $\~x\in U(\~A)$ whose pullback along $a$ is $x$, such that
\[
\~A/I\~A\simeq B\times B'
\]
for some finite \'etale $R$-algebra $B'$, with $a$ inducing the first projection. If $x:\Spec B\to U_R$ is a closed immersion, then $\~x:\Spec\~A\to U$ may also be chosen to be a closed immersion.
\end{lemma}

\begin{proof}
Suppose first that $x: \Spec B \to U_R$ is a closed immersion, and write $Y$ for the image $x(\Spec B)\subset U_R$. The immersion $Y\to X_R$ is proper, since $Y$ is finite over $R$ and $X_R$ is separated
over $R$. Hence $Y$ is closed in $X_R$ and therefore in $X$. Let $\@J$ denote the ideal sheaf of $Y$ in $X$ and let $\@I_0$ denote the ideal sheaf of $Y_F$ in $X_F$. Write $i:X_F\hookrightarrow X$ for the inclusion of the closed fiber. Since $Y_F=Y\times_X X_F$, we have an epimorphism $\@J\twoheadrightarrow i_*\@I_0$.

Fix a relatively very ample invertible sheaf $\@L$ on $X$. Serre vanishing implies that for $m>0$ sufficiently large, we have surjections
\begin{equation}
\label{eqn:surjection1}
H^0(X,\@J\otimes\@L^{\otimes m}) \twoheadrightarrow H^0(X_F,\@I_0\otimes\@L_F^{\otimes m})
\end{equation}
and
\begin{equation}
\label{eqn:surjection2}
H^0(X_F,\@I_0\otimes\@L_F^{\otimes m}) \twoheadrightarrow H^0\left(Y_F,(\@I_0/\@I_0^2) \otimes\@L_F^{\otimes m}|_{Y_F}\right).
\end{equation}
Write $V_m=H^0(X_F,\@I_0^2\otimes\@L_F^{\otimes m})$ for the kernel of \eqref{eqn:surjection2}. Set $W=X_F\setminus Y_F$. Applying \cite[Tag 0FD5]{Stacks} to the closed subscheme of $X_F$ defined by $\@I_0^2$, we may choose $m$ large enough such that $V_m$ also generates $\@L_F^{\otimes m}|_W$ and defines an immersion of $W$ into $\#P^{N-1}_F$, where $N = \dim_F(V_m)$.

Since $Y_F=\Spec(B\otimes_R F)$ is reduced, at every point $q\in Y_F$, the ideal $(\@I_0)_q$ is the maximal ideal of the $d$-dimensional regular local ring $\@O_{X_F,q}$. Consequently, $\@I_0/\@I_0^2$ has rank $d$ on $Y_F$. Since $B\otimes_R F$ is a reduced artinian $F$-algebra, it is a product of fields. Hence, $H^0\left(Y_F,(\@I_0/\@I_0^2) \otimes\@L_F^{\otimes m}|_{Y_F}\right)$ is free of rank $d$ over $\Gamma(Y_F,\@O_{Y_F})$. Fix a $\Gamma(Y_F,\@O_{Y_F})$-basis of $H^0(Y_F,(\@I_0/\@I_0^2)\otimes \@L_F^{\otimes m}|_{Y_F})$ and lift the basis elements to elements $s_1,\ldots, s_d \in H^0(X_F,\@I_0\otimes\@L_F^{\otimes m})$ using the surjection \eqref{eqn:surjection2}. We shall choose $v_1,\ldots,v_d\in V_m$ such that the common zero scheme of $s_1+v_1,\ldots,s_d+v_d$ is contained in $U_F$ and is smooth of dimension zero over $F$ away from $Y_F$. 

Let $D=X_F\setminus U_F$ be equipped with the reduced induced subscheme structure. Then $D\subset W$ and $\dim D\leq d-1$. Set $W_0= W$ and suppose by induction that $v_1,\ldots,v_{j-1}$ have been chosen such that 
\[
W_{j-1}=W\cap V(s_1+v_1,\ldots,s_{j-1}+v_{j-1})
\]
is smooth over $F$ of pure dimension $d-j+1$, if it is nonempty. The subsystem of the linear system $|\@L_F^{\otimes m}|$ defined by $Fs_j\oplus V_m$ induces an immersion $\iota_j\colon W_{j-1}\hookrightarrow \#P_F^N$, where $N=\dim_F(V_m)$. By the Bertini theorem \cite[Tag 0FD6]{Stacks}, there is a nonempty open subset $\Omega_j$ of the space $(\#P_F^N)^\vee$ parameterizing hyperplane sections in $\#P^N_F$ such that $\iota_j^{-1}(H)$ is smooth over $F$, for every $H\in\Omega_j(F)$. For each irreducible component $C$ of $W_{j-1}$ or of $D\cap W_{j-1}$, the hyperplanes containing $\iota_j(C)$ form a proper closed linear subset of $(\#P_F^N)^\vee$. Removing these finitely many subsets from $\Omega_j$ and intersecting with the affine chart where the coefficient of $s_j$ is nonzero gives a nonempty open subset. Since $F$ is infinite, this open subset contains an $F$-point $H_j$, corresponding to $s_j+v_j$ for some $v_j\in V_m$. Then
\[
W_j=\iota_j^{-1}(H_j)=W_{j-1}\cap V(s_j+v_j)
\]
is smooth over $F$. Since $W_j$ contains no irreducible component of the smooth scheme $W_{j-1}$, it is an effective Cartier divisor on $W_{j-1}$ and thus has pure dimension $d-j$ if it is nonempty.
Each irreducible component of $D\cap W_{j-1}$ meets $W_j$ in a proper closed subset. Therefore, $\dim(D\cap W_j)\leq d-1-j$ whenever $D\cap W_j$ is nonempty. In particular, $D\cap W_d=\emptyset$ and it follows that $W_d$ is finite \'etale over $F$, being quasicompact and smooth of relative dimension $0$ over $F$.

Lift $s_j + v_j$ for $1 \leq j \leq d$ to elements of $H^0(X,\@J\otimes\@L^{\otimes m})$ along \eqref{eqn:surjection1}, and let $Z\subset X$ denote the subscheme defined by their vanishing. Clearly, $Y\subset Z$. We claim that $Z_F$ agrees with $Y_F$ in a neighborhood of $Y_F$. To see this, trivialize $\@L_F^{\otimes m}$ at each $q \in Y_F$. The images of $s_1+v_1,\ldots, s_d+v_d$ form the prescribed basis of $\mathfrak m_q/\mathfrak m_q^2$. By Nakayama's lemma, these local equations generate $\mathfrak m_q=(\@I_0)_q$. Hence, the ideal sheaves of $Z_F$ and $Y_F$ agree in a neighborhood of $Y_F$. Since $Z_F\cap W=W_d$, we obtain
\[
Z_F=Y_F\amalg W_d\subset U_F.
\]
The morphism $Z\to\Spec A$ is projective. The locus $\~Z$ of points of $Z$ at which this morphism fails to be quasi-finite is closed and misses the closed fiber. Thus, the image of $\~Z$ in $\Spec A$ is closed and does not contain the closed point of $\Spec A$, which means that it is empty. Hence, we see that $Z$ is finite over $A$. The same argument applied to $Z\cap(X - U)$ shows that $Z\subset U$. At every point of $Z_F$, the $d$ equations defining $Z_F$ form a system of parameters in the $d$-dimensional regular local ring of $X_F$, and consequently, form a regular sequence. Since $X$ is flat over $A$, the fiberwise criterion for flatness of a complete intersection \cite[Tag 00MG]{Stacks} shows that $Z$ is flat over $A$ at every point of $Z_F$. By the openness of the flat locus, it follows that $Z$ is flat over $A$. Since $Y_F$ is nonempty, $Z$ is faithfully flat over $A$.

Let $\@J'$ be the ideal sheaf of $Y$ in $Z_R$. Since $Y$ is flat over $R$, the sequence
\[
0\to \@J'\to\@O_{Z_R} \to\@O_Y\to 0
\]
remains exact after applying $- \otimes_R F$. Hence, $\@J'\otimes_R F$ is the ideal of $Y_F$ in $Z_F$. Since $Z_F=Y_F\amalg W_d$, we see that $\@J'\otimes_R F$ vanishes at every point of $Y_F$. By Nakayama's lemma, we have $\@J'_q=0$, for every $q\in Y_F$. Now, $Y\cap \Supp(\@J')$ is  closed in $Y$, which is finite over $R$, and misses the closed fiber. Therefore, $Y\cap \Supp(\@J') = \emptyset$ and hence, $Y$ is both open and closed in $Z_R$. Writing $Z_R=Y\amalg Z'$, observe that $Z'$ is finite flat over $R$ and that $Z'_F=W_d$ is \'etale over $F$. By the fiberwise criterion for \'etaleness, $Z'\to\Spec R$ is \'etale at every point of its closed fiber. Since $Z'$ is finite over $R$, it is \'etale everywhere.

Take $\~A=\Gamma(Z,\@O_Z)$ and $B'=\Gamma(Z',\@O_{Z'})$. Let $a:\~A\to B$ be the morphism corresponding to restriction to $Y$, and let $\~x \in U(\~A)$ correspond to the closed immersion $Z\hookrightarrow U$. Then $\~x$ pulls back to $x$ along $a$ and we have 
\[
\~A/I\~A\simeq B\times B',
\]
with $a$ inducing the first projection. This proves the lemma in the case where $x$ is a closed immersion.

For an arbitrary $x\in U(B)$, choose a finite set of $R$-algebra generators of $B$ to obtain a closed immersion $j:\Spec B \hookrightarrow \#A^n_R$. Since $U_R$ is separated over $R$, the graph of $x$ is closed. Hence,
\[
(x,j):\Spec B \to U_R \times_R \#A^n_R
\]
is a closed immersion. Apply the conclusion of the lemma to $X\times_A \#P^n_A$, the open subscheme $U\times_A \#A^n_A$, and the point $(x,j)$ to get a faithfully flat $A$-algebra $\~A$, $a: \~A \to B$ and $\~x' \in (U \times_A \#A^n_A)(\~A)$ such that the pullback of $\~x'$ along $a$ is $(x,j)$ and we have $\~A/I\~A \simeq B \times B'$, for some finite \'etale $R$-algebra $B'$, with $a$ inducing the first projection. The projection of $\~x'$ to $U$ gives the desired lift $\~x$ of $x$. This completes the proof.
\end{proof}

\begin{remark}
When $B=R$, the decomposition asserted in Lemma \ref{lem:relative-multisection} makes the closed fibre of $\~A$ \'etale over $F$, so that $\~A$ is itself \'etale over $A$. Thus, one obtains the lifting property of \cite[Lemma 6.2.2]{CesSurvey}. The additional point in Lemma \ref{lem:relative-multisection} is that the residue fields of the finite reduced $F$-algebra $B\otimes_R F$ may be inseparable over $F$. This is needed in Proposition \ref{prop:support} below, where the prescribed closed points $s \in \#A^1_F$ may have residue fields that are inseparable extensions of $F$.
\end{remark}

Let $\@P$ denote the $k$-scheme of ordered pairs of opposite proper parabolic subgroups of $G$. By \cite[Expos\'e XXVI, Corollaires 3.5, 3.6 and 4.3.4(ii)]{SGA3}, the scheme $\Par(G)$ of parabolic subgroups of $G$ is smooth and projective over $k$, and $\@P$ is open in $\Par(G) \times_k \Par(G)$. Let $k_s$ be a separable closure of $k$. The connected components of $(\Par(G) \times_k \Par(G))_{k_s}$ that meet $\@P_{k_s}$ are precisely those indexed by $(t, t^{\rm op})$ where $t$ is the conjugacy class of a proper parabolic subgroup and $t^{\rm op}$ denotes the conjugacy class of the opposite parabolic. Since $\@P$ is defined over $k$, the Galois group $\Gal(k_s/k)$ permutes these components. Hence, their union descends to an open and closed $k$-subscheme $\-{\@P}$ of $\Par(G) \times_k \Par(G)$. Each geometric component of $\-{\@P}$ is a product of positive-dimensional flag varieties in which the opposite pairs form a nonempty open subset. Thus, $\@P$ is geometrically dense in $\-{\@P}$. Moreover, every connected component of $\-{\@P}$ is a smooth projective $k$-scheme of positive constant relative dimension.

\begin{proposition}
\label{prop:support}
Let $k$ be an infinite field, let $G$ be a reductive group over $k$ and let $(A,\mathfrak m)$ be a noetherian local $k$-algebra with residue field $F$. Let $S\subset\#A^1_F$ be a nonempty finite
reduced closed subscheme disjoint from $\{0,1\}$. For each $s\in S$, fix an ordered pair $(P_s,P_s^-)$ of opposite proper parabolic subgroups of $G_{F(s)}$, where $F(s)$ is the residue field of $s$. Then there exist a monic polynomial $f\in A[t]$, an affine scheme $W$, an \'etale morphism $p:W\to\#A^1_A$, and an ordered pair $(P,P^-)$ of opposite proper parabolic subgroups of $G_W$ such that, on setting $Z:=V(f)$, the following hold.
\begin{enumerate}[label=$(\arabic*)$]
\item $f(0),f(1)\in A^\times$ and $Z_F=S\amalg S'$ as closed subschemes of $\#A^1_F$, where $S'$ is finite \'etale over $F$.
\item The projection $W\times_{\#A^1_A}Z\to Z$ is an isomorphism.
\item Under the identification in $(2)$, the restriction of $(P,P^-)$ to $\Spec F(s)$ is $(P_s,P_s^-)$ for each $s\in S$.
\end{enumerate}
\end{proposition}

\begin{proof}
The prescribed pairs of opposite parabolics define a morphism  
\[
u_S: S=\coprod_{s\in S}\Spec F(s) \to \@P_F
\]
of schemes over $F$. For every connected component $C$ of $\-{\@P}$ for which $S_C=u_S^{-1}(C_F)$ is nonempty, set $B_C:=\Gamma(S_C,\@O_{S_C})$. Note that $(C\cap\@P)_F$ is dense in $C_F$ and $B_C$ is a nonzero finite reduced algebra over the infinite field $F$. Apply Lemma \ref{lem:relative-multisection} with $I=\mathfrak m$, $X=C_A$, $U=(C\cap\@P)_A$, $B=B_C$ and $x=u_S|_{S_C}$ to obtain a finite flat $A$-scheme $D_C = \Spec \~ A_C$, an $A$-morphism $v_C: D_C \to (C\cap\@P)_A$, and a decomposition
\[
(D_C)_F=S_C\amalg E_C 
\]
with $(v_C)_F|_{S_C}=u_S|_{S_C}$, where $E_C$ is finite \'etale over $F$. Taking the disjoint union over all components $C$ of $\-{\@P}$ for which $S_C=u_S^{-1}(C_F)$ is nonempty gives a finite flat $A$-scheme $D = \amalg_C D_C$ and an $A$-morphism $v:D\to\@P_A$ such that for $E=\coprod_C E_C$, we have 
\[
D_F=S\amalg E
\]
with $v_F|_S=u_S$.

We embed $D$ in $\#A^1_A$ using a method similar to \cite[Proof of Theorem 3.5]{CF}. Write $E=\coprod_{j=1}^m\Spec L_j$ and choose a primitive element $\alpha_j$ for each finite separable extension $L_j/F$. We may arrange the corresponding closed points of $\#A^1_F$ to be pairwise distinct and avoid $S\cup\{0,1\}$. Indeed, this can be done by successively replacing $\alpha_j$ with $\alpha_j + c_j$ so that corresponding closed point of $\#A^1_F$ avoids $S \cup \{0,1\}$ and the points corresponding to $\alpha_1, \ldots, \alpha_{j-1}$. The defining ideals of $S$ and of these closed points are pairwise comaximal in $F[t]$. We now apply the Chinese remainder theorem to obtain a closed immersion 
\[ 
\iota_F:D_F\hookrightarrow\#A^1_F - \{0,1\}
\]
whose restriction to $S$ is the original closed immersion
$S\hookrightarrow\#A^1_F - \{0,1\}$.

Now, set $B=\Gamma(D,\@O_D) = \prod_C \~A_C$. Since $D$ is finite flat over the local ring $A$, the $A$-module $B$ is free of finite rank $r$. Set $\-b:=\iota_F^*(t)\in B/\mathfrak mB$ and choose $b\in B$ lifting $\-b$. The surjection $F[t]\to B/\mathfrak mB$ sending $t$ to $\-b$ has kernel generated by a monic polynomial of degree $r$. Thus, $1, \-b,\ldots, \-b^{r-1}$ form an $F$-basis of $B/\mathfrak mB$. Consequently, $1, b, \ldots, b^{r-1}$ form an $A$-basis of $B$. Therefore, there exists a monic polynomial $f\in A[t]$ of degree $r$ and an isomorphism
\[
A[t]/(f)\xrightarrow{\sim} B
\]
by sending $t\mapsto b$. Identify $D$ with $Z=V(f)$ through this isomorphism. The induced embedding of the closed fiber is $\iota_F$. Thus, with $S'=\iota_F(E)$, we have $Z_F=S\amalg S'$ as closed subschemes of $\#A^1_F$, and $S'$ is finite \'etale over $F$. Since $Z_F$ is disjoint from $\{0,1\}$, both $f(0)$ and $f(1)$ have nonzero residue in $F$ and therefore, are units in $A$. This proves $(1)$.

Since $Z$ is finite over the local ring $A$, it has only finitely many closed points. Their images under $v: D \to \@P_A$ obtained above lie in a common affine open $V\subset\@P_A$, since $\@P_A$ is quasiprojective over $\Spec A$ by \cite[Tag 01ZY]{Stacks}. The open set $v^{-1}(V)$ contains every closed point of $Z$. Hence, $v$ factors through $V$. Now, the $A[t]$-algebra $R:=\Gamma(V,\@O_V)\otimes_A A[t]$ is smooth since $V$ is smooth over $A$. The morphism $v: Z \to V$ induces an $A[t]$-algebra homomorphism $R \to A[t]/(f)$. By \cite[Tag 07M7]{Stacks}, there exist an \'etale $A[t]$-algebra $R'$ for which the canonical map $A[t]/(f)\to R'/fR'$ is an isomorphism and an $A[t]$-algebra
homomorphism $R\to R'$ such that the composite 
\[
R \to R' \to R'/fR' \simeq A[t]/(f)
\]
is the $A[t]$-algebra homomorphism induced by $v:Z\to V$.

Set $W:=\Spec R'$ and let $p:W\to\#A^1_A$ be the structure morphism. The isomorphism $A[t]/(f)\simeq R'/fR'$ proves $(2)$, and the induced morphism $W\to V\subset\@P_A$ restricts to $v$ over $Z$. Pulling back the universal ordered pair on $\@P_A$ gives the opposite proper parabolic subgroups $P,P^-\subset G_W$. Since $v_F|_S=u_S$, their restriction to $\Spec F(s)$ is $(P_s,P_s^-)$  for each $s\in S$. This proves $(3)$.
\end{proof}

\section{Proof of the main theorem}
\label{section main theorem}

In view of Saltman's criterion \cite[Theorem 3.8]{Saltman}, the equivalence of retract rationality and universal $R$-triviality is tantamount to a lifting statement for $R$-trivial points of $G$ to local $k$-algebras. We start with the following observation about unipotent radicals of parabolics, which will be helpful in the proof of this lifting statement (Theorem \ref{thm:lifting}).

\begin{lemma}
\label{lem:unipotent}
Let $X$ be an affine scheme, let $G$ be a reductive group over $X$, and let $P\subset G$ be a parabolic subgroup. Then there exist a vector bundle $E\to X$ and an isomorphism of $X$-schemes
\[
\phi:E\xrightarrow{\sim}R_u(P)
\]
taking the zero section to the identity section. In particular, for every affine $X$-scheme $Y$ and every closed subscheme $Z\subset Y$, the restriction map
\[
R_u(P)(Y)\to  R_u(P)(Z)
\]
is surjective.
\end{lemma}

\begin{proof}
By \cite[Expos\'e~XXVI, Corollaire~2.5]{SGA3}, the unipotent radical $R_u(P)$ is isomorphic as an $X$-scheme to the total space of a vector bundle $E\to X$. Choose such an isomorphism $\psi:E\xrightarrow{\sim}R_u(P)$, and let $a\in E(X)$ be the section corresponding to the identity section of $R_u(P)$. If $\tau_a$ denotes translation by $a$ on $E$, then $\phi=\psi\circ\tau_a$ takes the zero section to the identity section.

Write $Y=\Spec B$ and $Z=\Spec(B/I)$. Let $M$ be the finitely generated projective $B$-module of sections of the pullback of $E$ to $Y$. The module of sections of its restriction to $Z$ is $M/IM$.
Thus, under $\phi$, the restriction map in the statement identifies with the quotient map $M\twoheadrightarrow M/IM$. 
\end{proof}

We are now set to prove the main lifting theorem for $R$-trivial elements in a semisimple simply connected absolutely almost simple group from the residue field of a local $k$-algebra to the local $k$-algebra.

\begin{theorem}
\label{thm:lifting}
Let $k$ be an infinite field and let $G$ be a semisimple, simply connected, absolutely almost simple group over $k$. For every local $k$-algebra $(A,\mathfrak m)$ with residue field $F$, one has
\[
RG(F)\subseteq\im\left(G(A)\to G(F)\right).
\]
\end{theorem}

\begin{proof}
Suppose first that $A$ is noetherian and let $g\in RG(F)$. Then there is a rational map $h:\#P^1_F\dashrightarrow G_F$ defined at $0$ and $1$ with $h(0)=e$ and $h(1)=g$. Since $F$ is infinite, by precomposing $h$ with a suitable automorphism of $\#P^1_F$ fixing $0$ and $1$, we may assume that $h$ is also defined at $\infty$. Let $S$ be the complement of the largest open subscheme of $\#P^1_F$ on which $h$ is defined, with reduced induced subscheme  structure. If $S$ is empty, then $h$ is constant, since $G_F$ is affine, and in this case, $g=e$ trivially lifts to $G(A)$. We may therefore assume that $S$ is a nonempty finite reduced closed subscheme of $\#A^1_F$ disjoint from $\{0, 1\}$.

Fix a closed embedding $G\hookrightarrow\#A^m_k$. For each $s\in S$, we claim that the group $G_{F(s)}$ is isotropic. To see this, write the composite 
\[
\#P^1_F \stackrel{h}{\dashrightarrow} G_F \hookrightarrow \#A^m_F
\]
as $(p_1/q, \ldots, p_m/q)$ with $p_1, \ldots, p_m, q\in F[t]$, $\gcd(p_1,\ldots, p_m, q)=1$ and $q(0)q(1)\neq0$. For every $s\in S$, there exists some $1 \leq i_s \leq m$ such that $p_{i_s}(s) \neq 0$ and $q(s)=0$. Then $h_{F(s)}: \#P^1_{F(s)} \dashrightarrow G_{F(s)}$ is not defined at the $F(s)$-rational point lying over $s$ and by \cite[Lemma 3.1]{BHS}, the group $G_{F(s)}$ is isotropic. 

Choose an ordered pair $(P_s,P_s^-)$ of opposite proper parabolic subgroups of $G_{F(s)}$, for every $s \in S$. Applying Proposition \ref{prop:support}, we obtain a monic polynomial $f\in A[t]$, an affine scheme $W$, an \'etale morphism $p:W\to\#A^1_A$, and opposite
proper parabolic subgroups $P,P^-\subset G_W$ restricting to $(P_s,P_s^-)$, for every $s \in S$.

Set $Z=V(f) \subseteq \#A^1_A$. Since $f$ is monic, its homogenization defines $Z$ as a closed subscheme of $\#P^1_A$, which does not contain $\infty$. The open subscheme $U=\#P^1_A\setminus Z$ contains $0$ and $1$ as well, since $f(0)$ and $f(1)$ are units. By Proposition \ref{prop:support}, we have $Z_F=S\amalg S'$ with $S'$ finite \'etale over $F$, and the projection $W\times_{\#P^1_A}Z\to Z$ is an isomorphism. We use this isomorphism to regard $Z$ as a closed subscheme of $W$. Set $W^\circ=W\setminus Z=W\times_{\#P^1_A}U$. Since $U=\#P^1_A - Z$ and $W\times_{\#P^1_A}Z\to Z$ is an isomorphism, $U$ and $W$ form an elementary Nisnevich cover of $\#P^1_A$. Passing to the closed fiber gives an elementary Nisnevich cover of $\#P^1_F$ by $U_F$ and $W_F$. Write $\gamma=p_F^*(h|_{U_F})\in G(W_F^\circ)$.

Write $W=\Spec C$ and let $\widehat C$ be the $f$-adic completion of $C$. Set $\widehat W=\Spec\widehat C$ and $\widehat W^\circ=\widehat W\times_W W^\circ=\Spec(\widehat C[1/f])$. Let $\widehat\gamma$ be the pullback of $\gamma$ to $\widehat W_F^\circ=(\widehat W^\circ)_F$. Since $C$ is noetherian, $\widehat C$ is flat over $C$ and $\widehat C/\mathfrak m\widehat C$ is the $\-f$-adic completion of $C/\mathfrak m C$, where $\-f$ denotes the reduction of $f$ modulo $\mathfrak m$ \cite[Tag 0BNH]{Stacks}. For each $w\in Z_F$, the local ring $\@O_{W_F,w}$ is a discrete valuation ring since $W_F$ is \'etale over $\#A^1_F$. The element $\-f$ is a uniformizer, since it cuts out the reduced subscheme $Z_F$ on $W_F$. Set $K_w=\Frac(\widehat{\@O}_{W_F,w})$. Decomposing the Artinian rings $(C/\mathfrak m C)/(\-f^n)$ into their local factors and passing to the inverse limit gives the isomorphism 
\[
\widehat C/\mathfrak m\widehat C \simeq\prod_{w\in Z_F}\widehat{\@O}_{W_F,w}.
\]
By inverting $f$, we obtain an isomorphism
\[ 
\widehat C[1/f]/\mathfrak m\widehat C[1/f] \simeq\prod_{w\in Z_F}K_w.
\]
Let $\gamma_w\in G(K_w)$ be the restriction of $\widehat\gamma$ to $\Spec K_w$. Over the henselian discrete valuation ring $\widehat{\@O}_{W_F,w}$, the group $G$ is semisimple and simply connected, and its special fiber is absolutely almost simple and contains the proper parabolic $P_w$. By \cite[Lemme 4.5(1)]{Gille},
\[
G(K_w)=G(K_w)^+\cdot G(\widehat{\@O}_{W_F,w}).
\]
Since $K_w$ is infinite, \cite[Fait 4.3(2)]{Gille} gives $G(K_w)^+=\langle R_u(P)(K_w),R_u(P^-)(K_w)\rangle$. Thus we may write $\gamma_w=\epsilon_w\rho_w$ with $\epsilon_w\in G(K_w)^+$ and $\rho_w\in G(\widehat{\@O}_{W_F,w})$ (compare \cite[proof of Theorem 3.2]{BHS}). For $w\in S'$ we may take $\epsilon_w=e$, since $h$ is defined at the image of $w$. The tuple $(\rho_w)_{w\in Z_F}$ defines a section $\rho\in G(\widehat W_F)$. By inserting identity factors if necessary, we may choose $Q_1,\ldots,Q_\ell\in\{P,P^-\}$ such that $\epsilon_w=\prod_{j=1}^{\ell}u_{w,j}$ with $u_{w,j}\in R_u(Q_j)(K_w)$ for every $w$. For each $j$, the tuple $(u_{w,j})_{w\in Z_F}$ defines an element of $R_u(Q_j)(\widehat W_F^\circ)$. Since $\widehat W_F^\circ$ is closed in the affine scheme $\widehat W^\circ$, Lemma \ref{lem:unipotent} lifts this element to $u_j\in R_u(Q_j)(\widehat W^\circ)$. Their product $c=u_1\cdots u_\ell$ restricts to $\-c=(\epsilon_w)_{w\in Z_F}$ on $\widehat W_F^\circ$, and we have 
\begin{equation}
\label{eqn:gluing}
\widehat\gamma=\-c\,\rho|_{\widehat W_F^\circ}.
\end{equation}
The composite $\widehat W\to W\xrightarrow{p}\#A^1_A \hookrightarrow\#P^1_A$ is affine and flat, and its base change to $Z$ is an isomorphism since $C/fC\simeq\widehat C/f\widehat C$. By \cite[Lemma 7.1]{CesnaviciusQS}, we may therefore glue the trivial right $G$-torsors on $\widehat W$ and $U$ using left multiplication by $c$ from the $\widehat W$-trivialization to the
$U$-trivialization on $\widehat W^\circ$. Denote the resulting torsor on $\#P^1_A$ by $\@E$. By \eqref{eqn:gluing}, $h|_{U_F}$ and $\rho$ glue to give a section of $\@E_F$ over $\#P^1_F$.
Since $A$ is local, $G_A$ is semisimple, and $\@E_F$ is trivial, \cite[Lemma~8.3]{CesnaviciusQS} shows that $\@E$ is pulled back from a $G_A$-torsor $\@E_0$ on $\Spec A$. Pulling back along the
$\infty$-section identifies $\@E_0$ with $\infty^*\@E$, which is trivial since $\infty$ factors through $U$. Hence $\@E$ is trivial.

Choose a global section of $\@E$ and write $a_U\in G(U)$ for its expression in the chosen trivialization over $U$. Its reduction and the section defined by $(h|_{U_F},\rho)$ differ by right multiplication by an element $b\in G(\#P^1_F)=G(F)$, since $G$ is affine. Thus,
$h|_{U_F}=\-{a}_U b$. Evaluating at $0$ and $1$ gives
\[
g=\-{a}_U(1)\,\-{a}_U(0)^{-1}.
\]
Consequently, the element $a_U(1)a_U(0)^{-1}\in G(A)$ is a lift of $g$. This proves the theorem in the case where $A$ is noetherian.

Finally, let $A$ be an arbitrary local $k$-algebra. For $g\in RG(F)$, choose $h: \#P^1_F \dashrightarrow G_F$ as above with $h(0)=e$ and $h(1) = g$ and write the composite 
\[
\#P^1_F \stackrel{h}{\dashrightarrow} G_F \hookrightarrow \#A^m_F
\] 
as $(p_1/q, \ldots, p_m/q)$ with $p_1, \ldots, p_m, q\in F[t]$ and $q(0)q(1)\neq0$. Let $F_0\subset F$ be the field generated over $k$ by the coefficients of the polynomials $p_1, \ldots, p_m$ and $q$. Since the defining equations of $G$ have coefficients in $k$, the same formulas give a rational map $h_0:\#P^1_{F_0}\dashrightarrow G_{F_0}$ with $h_0(0)=e$, and $g_0=h_0(1)\in RG(F_0)$ maps to $g$. Lift a finite set of field generators of $F_0/k$ to $A$ and denote by $A'$ the $k$-subalgebra generated by them. Then $A_0=A'_{A'\cap\mathfrak m}$ is a noetherian local $k$-algebra with residue field $F_0$, and the local map $A_0\to A$ induces the given inclusion $F_0\hookrightarrow F$. By the noetherian case, $g_0$ lifts to $G(A_0)$ and hence, to $G(A)$.
\end{proof}

This has the following application to lifting endpoints of $\#A^1$-ghost homotopies. We record the statement here since it is of independent interest.

\begin{corollary}
\label{cor:ghost}
Under the hypotheses of Theorem \ref{thm:lifting}, let $A$ be a local $k$-algebra with residue field $F$, and suppose that $g_0,g_1\in G(F)$ have the same image in $\pi_0^{\#A^1}(G)(F)$. If $g_0$ lifts to $G(A)$, then so does $g_1$.
\end{corollary}

\begin{proof}
By \cite[Corollary 3.3]{BHS}, we have $\pi_0^{\#A^1}(G)(F) = G(F)/R$, so
\[
g:=g_0^{-1}g_1\in RG(F).
\]
By Theorem \ref{thm:lifting}, choose $\~g \in G(A)$ lifting $g$. If $\~g_0$ lifts $g_0$ to $G(A)$, then $\~g_1:=\~g_0\~g$ lifts $g_1$ to $G(A)$.
\end{proof}

We are now set to prove the main application of the lifting theorem (Theorem \ref{thm:lifting}) to answer \cite[Questions 7.5 (2)]{Gille} for all semisimple simply connected groups.

\begin{theorem}
\label{thm:retract}
Let $k$ be an infinite field and let $G$ be a semisimple, simply connected $k$-group. The following conditions are equivalent:
\begin{enumerate}[label=$(\arabic*)$]
\item $G(K)/R=1$ for every field extension $K/k$;
\item $G$ is retract $k$-rational.
\end{enumerate}
\end{theorem}
\begin{proof}
Assume (1). Suppose first that $G$ is absolutely almost simple. For every local $k$-algebra $A$ with residue field $F$, we have $RG(F)=G(F)$. Theorem 4.2 therefore gives the surjectivity of $G(A)\to G(F)$. By Saltman’s criterion \cite[Theorem 3.8]{Saltman}, $G$ is retract $k$-rational.

In general, write $G$ as 
\[
G\simeq\prod_{i=1}^{r} R_{k_i/k}H_i,
\]
where each $k_i/k$ is finite separable, each $H_i$ is an absolutely almost simple simply connected $k_i$-group \cite[Expos\'e XXIV, Proposition 5.10]{SGA3} and $R_{k_i/k}$ denotes the Weil restriction. Fix $i$ and a field extension $E/k_i$. The multiplication map $k_i\otimes_k E\to E$ exhibits $E$ as a direct factor of the finite \'etale $E$-algebra $k_i\otimes_k E$. Hence, $(H_i)_E$ is a direct factor of $G_E$. By functoriality, $H_i(E)/R$ is a retract of $G(E)/R$, so $H_i(E)/R=1$. The absolutely almost simple case now shows that $H_i$ is retract $k_i$-rational. Since the Weil restriction of an affine space is also an affine space, it follows that $G$ is retract $k$-rational.

We include the converse for the convenience of readers. Assume $(2)$ and choose a nonempty open subscheme $U\subset G$ which is a retract of a nonempty open subscheme $V$ of affine space. Let $K/k$ be a field extension. Since $K$ is infinite, $V(K)$ is nonempty, and the line joining any two of its points shows that $V(K)/R$ is a singleton. By functoriality, $U(K)/R$ is a retract of this singleton. By \cite[Proposition 11]{CTS77}, the natural map $U(K)/R\to G(K)/R$ is bijective. Thus $G(K)/R=1$.
\end{proof}

\section{Weak approximation for \texorpdfstring{$R$}{R}-trivial elements}
\label{section weak approx}

Recall that for any algebraic group $G$ over a field $k$ and any finite set $S$ of pairwise independent nontrivial valuations on $k$, we have a natural diagonal map
\[
G(k) \to \prod_{v \in S} G(k_v).
\]
One says that $G$ satisfies \emph{weak approximation with respect to $S$} if the image of the above map is dense. One says that $G$ satisfies \emph{weak approximation} if it satisfies weak approximation with respect to any finite set $S$ of pairwise independent nontrivial valuations of $k$. As a consequence of Theorem \ref{thm:lifting}, we give a proof of weak approximation for $R$-trivial elements in semisimple, simply connected anisotropic groups. However, we note that the proof also works uniformly in isotropic and anisotropic cases.

\begin{theorem}
\label{thm:weak-approximation-R}
Let $k$ be an infinite field and let $G$ be a semisimple, simply connected, absolutely almost simple group over $k$. Let $K/k$ be a field extension and let $S$ be a finite set of pairwise independent nontrivial valuations of $K$. For $v\in S$, let $K_v$ denote the completion of $K$ at $v$. Then the natural map
\[
RG(K) \to \prod_{v\in S}RG(K_v)
\]
has dense image (with respect to the product of the induced valuation topologies).
\end{theorem}

\begin{proof}
Let $H$ be the closure of the image of $RG(K)$ in $\prod_{w\in S}G(K_w)$. For each $v\in S$, let $\iota_v:G(K_v)\to\prod_{w\in S}G(K_w)$ denote the natural inclusion. Since $H$ is a subgroup and $S$ is finite, it suffices to show that $\iota_v(g)\in H$ for every $v\in S$ and every $g\in RG(K_v)$.

Fixing $v \in S$ and $g \in RG(K_v)$, choose a rational map $h:\#A^1_{K_v}\dashrightarrow G_{K_v}$ defined at $0$ and $1$ with $h(0)=e$ and $h(1)=g$ and let $U_h$ denote the largest open subset of $\#A^1_{K_v}$ on which $h$ defines a morphism. Then $h$ is defined over a finitely generated subfield $E=K(a_1,\ldots, a_n)\subseteq K_v$. Write $a=(a_1,\ldots,a_n)$ and let $\mathfrak p$ be the kernel of
\[
B=K[X_1,\ldots,X_n,T]\to  E(t),
\]
mapping $X_i\mapsto a_i$ and $T\longmapsto t$. The residue field of $B_{\mathfrak p}$ is $E(t)$. The path $u\mapsto h(ut)$ shows that $h(t)\in RG(E(t))$. By Theorem \ref{thm:lifting}, $h(t)$ lifts to $G(B_{\mathfrak p})$. Since $G$ is of finite presentation, this lift extends to a morphism
$f:U\to G_K$ on an open neighborhood $U$ of $\mathfrak p$ in $\#A^{n+1}_K$. Thus $f(a_1,\ldots,a_n,t)=h(t)$ on a nonempty open subset $V\subseteq\#A^1_E$.

Let $N=\prod_{w\in S}N_w$ be a basic open neighborhood of $\iota_v(g)$. The map
\[
U_h(K_v)\times U_h(K_v)\to G(K_v)
\]
defined by $(s,t)\mapsto h(t)h(s)^{-1}$ is continuous and sends $(0,1)$ to $g$. Since $V(K_v)$ is dense in $K_v$, we may choose $s,t\in V(K_v)$ sufficiently close to $0$ and $1$, respectively, such that
\[
f(a_1,\ldots, a_n, t)f(a_1,\ldots, a_n, s)^{-1}=h(t)h(s)^{-1}\in N_v.
\]
Choose $b\in U(K)$, which is possible since $K$ is infinite. Applying the approximation theorem for independent valuations \cite[Chapter VI, \textsection 7, no. 2, Theorem 1]{BourbakiCA}, we may choose $p$ and $q\in U(K)$ arbitrarily close to $(a_1,\ldots, a_n, t)$ and $(a_1,\ldots, a_n, s)$, respectively, at the place $v$, and both arbitrarily close to $b$ at every $w\in S - \{v\}$. By continuity, we can therefore arrange that $r=f(p)f(q)^{-1} \in N_w$ for every place $w \in S$ (since $f(b)f(b)^{-1}=e\in N_w$, whenever $w \neq v$). The rational map $\#A^1_K \dashrightarrow G_K$ given by 
\[
u\mapsto f\left(q+u(p-q)\right)f(q)^{-1}
\]
is defined at $0$ and $1$, and connects $e$ and $r$. Thus, $r\in RG(K)$ and its image lies in $N$. Thus, every basic open neighborhood of $\iota_v(g)$ meets the image of $RG(K)$. This proves that $\iota_v(g)\in H$, as desired.
\end{proof}

\begin{corollary}
\label{cor:weak-approximation-classes}
With the notation of Theorem \ref{thm:weak-approximation-R}, for every $g\in G(K)$, the natural map
\[
gRG(K)\to \prod_{v\in S}gRG(K_v)
\]
has dense image. Moreover, if $RG(K_v)$ is open in $G(K_v)$ for every $v\in S$, then a point $(x_v)_{v\in S}\in\prod_{v\in S}G(K_v)$ lies in the closure of the image of $G(K)$ if and only if there exists $g\in G(K)$ such that $x_v$ is $R$-equivalent to $g$ over $K_v$ for every $v\in S$. In particular, $G$ satisfies weak approximation with respect to $S$ if and only if the map
\[
G(K)/R\to\prod_{v\in S}G(K_v)/R
\]
is surjective.
\end{corollary}

\begin{proof}
For $g\in G(K)$, write $g_v$ for its image in $G(K_v)$. The first assertion follows from Theorem \ref{thm:weak-approximation-R} and left translation by $(g_v)_{v\in S}$. In particular, if $x_v$ is
$R$-equivalent to $g_v$ for every $v\in S$, then $x=(x_v)_{v\in S}$ lies in the closure of the diagonal image of $G(K)$. This proves sufficiency in the second assertion.  To prove necessity, suppose that $x$ lies in the closure of the image of $G(K)$. By hypothesis, each $R$-equivalence class $x_vRG(K_v)$ is open in $G(K_v)$. Their product is therefore an open neighborhood of $x$ and contains the image of $g$ for some $g\in G(K)$. Thus $g_v$ is $R$-equivalent to $x_v$ for every $v\in S$.
\end{proof}

\begin{remark}
By \cite[Lemma 7]{Biswas}, the condition $RG(K_v)$ is open in $G(K_v)$ for every $v\in S$ in Corollary \ref{cor:weak-approximation-classes} holds when $S$ consists of rank $1$ valuations (not necessarily discrete). In \cite{Biswas}, an example of an adjoint group $G$ over a field $K$ with a discrete valuation $v$ such that $G(K)/R=1$ and $G(K_v)/R\ne 1$ is given. 
\end{remark}

\begin{remark}
\label{rmk:weak-approximation-SK1}
Corollary \ref{cor:weak-approximation-classes} can be used to recover the following classical result (see \cite[Proof of Theorem 4.7]{CTGP}).  Let $D$ be a central division algebra of degree at least two over an infinite field $K$, and let $S$ be a finite set of inequivalent discrete valuations of $K$. Put $G=\mathrm{SL}_1(D)$ and
$D_v=D\otimes_K K_v$. Then $G$ satisfies weak approximation at $S$ if and only if
\[
\mathrm{SK}_1(D)\to \prod_{v\in S}\mathrm{SK}_1(D_v)
\]
is surjective. This follows from the identification $G(K)/R \simeq \mathrm{SK}_1(D)$ given by \cite[Th\'eor\`eme 7.1]{Gille} and Corollary \ref{cor:weak-approximation-classes}. In particular, if $\mathrm{SK}_1(D_v)=1$ for every $v\in S$, then $[D^\times,D^\times]$ is dense in $\prod_{v\in S}G(K_v)$. 
\end{remark}

\end{document}